\documentclass[11pt]{article}

\usepackage[margin=1in]{geometry}
\usepackage{amsmath,amssymb,amsthm,mathtools}
\usepackage{enumitem}
\usepackage{microtype}
\usepackage[hidelinks]{hyperref}

\newtheorem{theorem}{Theorem}[section]
\newtheorem{proposition}[theorem]{Proposition}
\newtheorem{lemma}[theorem]{Lemma}
\newtheorem{fact}[theorem]{Fact}
\newtheorem{conjecture}[theorem]{Conjecture}
\theoremstyle{definition}

\theoremstyle{remark}
\newtheorem{remark}[theorem]{Remark}

\newcommand{\C}{\mathbb C}
\newcommand{\R}{\mathbb R}

\newcommand{\T}{\mathbb T}
\newcommand{\D}{\mathbb D}

\newcommand{\Sphere}{\mathbb S}
\newcommand{\one}{\mathbf 1}
\newcommand{\ill}{\operatorname{ill}}
\newcommand{\supp}{\operatorname{supp}}
\newcommand{\intr}{\operatorname{int}}
\newcommand{\proj}{\operatorname{proj}}
\newcommand{\ang}{\operatorname{ang}}

\newcommand{\sign}{\operatorname{sign}}
\newcommand{\ii}{\mathrm i}

\title{Illumination of Real and Complex\\
1-Symmetric Convex Bodies}
\author{Liran Rotem, Alon Schejter and Boaz Slomka}
\date{October 2026}

\begin{document}
\maketitle

\begin{abstract}
We resolve the classical and fractional complex illumination conjectures within the
complex 1-symmetric class in dimensions at least two and at least
three, respectively. We also prove the bound $\mathrm{ill}(K)\le 3\cdot 2^{n-2}+1$ for real 1-symmetric bodies that are not affine images of the cube, improving existing bound.
\end{abstract}

\section{Introduction}\label{sec:introduction}

\subsection{The illumination problem}

Let $K\subseteq\R^n$ be a convex body, that is, a compact convex set
with nonempty interior $\intr(K)$. A vector $d\in\R^n\setminus\{0\}$
\emph{illuminates} a point $x\in\partial K$ if
$x+td\in\intr(K)$ for some $t>0$. We write
\[
I_K(x)=\{d\in\R^n\setminus\{0\}:d\text{ illuminates }x\}.
\]
A finite set $V\subseteq\R^n\setminus\{0\}$ \emph{illuminates} $K$ if
\[
V\cap I_K(x)\neq\varnothing
\qquad(x\in\partial K).
\]
The minimum cardinality of such a set is the \emph{illumination number}
of $K$, denoted by $\ill(K)$.

The illumination number is invariant under invertible affine maps,
and $\ill([-1,1]^n)=2^n$. The classical illumination conjecture of
Hadwiger and Boltyanski~\cite{hadwiger1960,boltyanski1960} asserts
that affine images of the cube are the unique maximizers of this quantity.

\begin{conjecture}[Classical illumination problem]
\label{conj_cla}
Let $n\geq2$, and let $K\subseteq\R^n$ be a convex body. Then
$\ill(K)\leq2^n$, with equality if and only if $K$ is an affine
image of the cube.
\end{conjecture}

The illumination problem is equivalent to Hadwiger's covering problem
and has been studied extensively. The conjecture is known in the
plane~\cite{Levi55}, for smooth convex bodies (where $\ill(K)=n+1$)
\cite{Levi55}, for zonoids~\cite{boltjanski92}, and for centrally
symmetric bodies in $\R^3$~\cite{Lassak84}. More recently, it was
established for all 1-symmetric bodies~\cite{SunVrits24_1sym}, with
further results for 1-unconditional bodies~\cite{SunVrit24_uncon}.
For additional results and background, see
\cite{BezKhan18,Rotem2026} and the references therein.

For arbitrary convex bodies, the classical estimate
$O(4^n\sqrt{n}\log n)$~\cite{ErdRog64} stood for decades.
In~\cite{Huang2021}, the first subexponential improvement was obtained,
namely $O\!\left(\binom{2n}{n}e^{-c\sqrt{n}}\right)$, by combining
weighted covering ideas with thin-shell estimates from asymptotic
geometric analysis. This was subsequently improved in
\cite{campos2022hadwigers} to $4^n\exp(-cn/(\log n)^8)$ using
advances related to Bourgain's slicing problem. Together with the
subsequent resolution of that problem
\cite{klartag2024affirmativeresolutionbourgainsslicing}, this
approach yields a bound of the form $(4-\varepsilon)^n$.
Most recently, Gorodzha
\cite{gorodzha2026fractionalilluminationoptimalexponential}
established the bound $2^n(n\log n+n\log\log n+O(n))$, attaining
the conjectured exponential base. The key to this last development
lies in the fractional version of the problem.

Nasz\'odi~\cite{Naszodi09} introduced fractional illumination.
An \emph{illumination measure} of $K$ is a nonnegative Borel
measure $\mu$ on $\R^n\setminus\{0\}$ satisfying
\[
\mu(I_K(x))\geq1
\qquad(x\in\partial K).
\]
The \emph{fractional illumination number} of $K$ is
\[
\ill^*(K)=\inf\left\{
\mu(\R^n\setminus\{0\}):
\mu\text{ is an illumination measure of }K
\right\}.
\]
Assigning unit mass to each direction in an illuminating set gives
$\ill^*(K)\leq\ill(K)$. Moreover, both quantities equal $2^n$
when $K$ is an affine image of the cube. The fractional illumination
conjecture asserted that $\ill^*(K)\leq 2^n$ for every convex body
$K\subseteq\R^n$, with equality only for affine images of the cube.

Weighted covering numbers for convex bodies were introduced
in~\cite{artsteinavidanraz2011} and further developed in
\cite{artsteinavidan2013weighted} in the context of Hadwiger's
conjecture. The latter work completed the centrally symmetric
case of the fractional illumination conjecture by characterizing
the equality cases in Nasz\'odi's bound $\ill^*(K)\leq 2^n$.
It also established inequalities relating weighted and ordinary
covering numbers, subsequently sharpened by Nasz\'odi using
the Lov\'asz--Stein greedy covering theorem~\cite{Naszodi16covering}.
At the scales relevant to Hadwiger's problem, these inequalities
allow one to pass from suitable fractional covering bounds to
classical covering bounds with a loss of order $n\log n$.

Gorodzha~\cite{gorodzha2026fractionalilluminationoptimalexponential}
recently resolved the fractional illumination conjecture in full.
Remarkably, the proof was discovered by OpenAI's GPT-6 Pro,
as described in the appendix of his paper. The key new ingredient
is the construction of optimal covering measures through the
minimization of an overlap energy. Combined with the previously
established inequalities relating weighted and ordinary covering
numbers, this yields the classical bound $O(2^n n\log n)$.

\subsection{1-unconditional and 1-symmetric bodies}

We write $[n]=\{1,\ldots,n\}$, denote the standard basis of $\R^n$
or $\C^n$ by $e_1,\ldots,e_n$, and set $\one=(1,\ldots,1)$.
A convex body $K\subseteq\R^n$ is \emph{1-unconditional} if
\[
(a_1x_1,\ldots,a_nx_n)\in K
\qquad
\bigl(x\in K,\ (a_1,\ldots,a_n)\in[-1,1]^n\bigr).
\]
It is \emph{1-symmetric} if, in addition, it is invariant under
coordinate permutations.

Sun and Vritsiou~\cite{SunVrit24_uncon} settled the illumination
conjecture for 1-unconditional convex bodies in dimensions three
and four, as well as for several classes in higher dimensions.
For 1-symmetric bodies, Tikhomirov~\cite{tikhomirov_2017} proved
the conjecture in sufficiently large dimensions by a probabilistic
argument. Sun and Vritsiou~\cite{SunVrits24_1sym} subsequently
settled it in all dimensions by a deterministic construction,
also correcting an auxiliary statement in the earlier argument.

Their construction uses directions of the form
\[
v_{b,k}=b_ke_k+\delta\sum_{j\neq k}b_je_j,
\qquad b\in\{-1,1\}^n,\quad k\in[n],
\]
where $\delta>0$ is sufficiently small. A variant of the underlying
illumination criterion, used in the present paper, is as follows.
For $\delta$ sufficiently small depending only on $n$, the vector
$v_{b,k}$ illuminates $x\in\partial K$ whenever
\[
b_j=-\sign(x_j)
\quad\text{for every }j\text{ with }|x_j|=\|x\|_\infty,
\qquad |x_k|=\|x\|_\infty;
\]
see Lemma~\ref{lem:deep_real}. We use the term \emph{deep illumination}
for the associated combinatorial condition, adapting the terminology
of~\cite{SunVrits24_1sym}.

Sun and Vritsiou constructed a set of $2^n$ directions that
simultaneously illuminates every real 1-symmetric convex body.
They also showed that, for $n\geq3$, every such body $K$ that is
not an affine image of the cube satisfies
\[
\ill(K)\leq2^n-2.
\]
The illuminating set in this latter statement may depend on $K$.

\subsection{The complex illumination problems}

A \emph{complex convex body} $K\subseteq\C^n$ is the unit ball
of a norm on $\C^n$. Equivalently, it is a convex body in
$\C^n\cong\R^{2n}$ satisfying
\[
e^{\ii\theta}x\in K
\qquad(x\in K,\ \theta\in\R).
\]
The definitions of illuminating directions, illumination measures,
and illumination numbers extend to this setting by replacing
$\R^n$ with $\C^n$. Throughout the complex setting, affine maps
are understood to be complex affine maps.

The complex illumination problems were introduced
in~\cite{Rotem2026}, with the polydisc playing the role of the
real cube. Writing $\D=\{z\in\C:|z|\leq1\}$, the authors proved that
\[
\ill(\D^n)=2^{n+1}-1,
\qquad
\ill^*(\D^n)=2^n.
\]
These identities motivate the following conjectures.

\begin{conjecture}[Complex illumination problem]
\label{complexHad}
Every complex convex body $K\subseteq\C^n$ satisfies
\[
\ill(K)\leq\ill(\D^n)=2^{n+1}-1,
\]
with equality if and only if $K$ is an affine image of the polydisc.
\end{conjecture}

\begin{conjecture}[Fractional complex illumination problem]
\label{conj:frac_complex_ill_conj}
Every complex convex body $K\subseteq\C^n$ satisfies
\[
\ill^*(K)\leq\ill^*(\D^n)=2^n.
\]
\end{conjecture}

Unlike in the real setting, the fractional complex conjecture does
not follow directly from the classical complex conjecture and the
inequality $\ill^*(K)\leq\ill(K)$, since the proposed upper bounds differ.

The original formulation
of Conjecture~\ref{conj:frac_complex_ill_conj}
in~\cite{Rotem2026} also asserted that equality holds only for affine
images of the polydisc. Subsequent constructions obtained with AI
assistance yield complex convex bodies outside this class satisfying
$\ill^*(K)=2^n$, and a broader family of potential equality cases
has been proposed. We therefore state the fractional conjecture
here without a characterization of equality \cite{hexagon:2611.00007v1}.

A complex convex body $K\subseteq\C^n$ is \emph{1-unconditional} if
\[
(a_1x_1,\ldots,a_nx_n)\in K
\qquad(x\in K,\ (a_1,\ldots,a_n)\in\D^n).
\]
As in the real setting, it is \emph{1-symmetric} if it is also
invariant under coordinate permutations.

\subsection{Main results and organization of the paper}

We establish the classical and fractional complex illumination
bounds for 1-symmetric bodies in every dimension $n\geq2$.
For the classical problem, we also establish the conjectured
characterization of equality. For the fractional problem, we prove
a strict inequality for bodies other than affine images of the
polydisc when $n\geq3$. In the real setting, we improve the bound
$2^n-2$ for 1-symmetric bodies in dimensions $n\geq4$.

Our proofs adapt the methods of~\cite{SunVrits24_1sym} to reduce
the geometric problem to the construction of finite families
satisfying suitable deep illumination conditions.
Section~\ref{sec:preliminaries} develops the required tools in
parallel for the real and complex settings.
Lemmas~\ref{lem:deep_real} and~\ref{lem:deep} handle boundary
points whose coordinates do not all have the same modulus, while
Lemmas~\ref{lem:equal_real} and~\ref{lem:equal} treat the remaining
points. Propositions~\ref{prop:common_real} and~\ref{prop:common}
formulate the resulting combinatorial reductions.

Section~\ref{sec:real} establishes the following bound.

\begin{theorem}
\label{thm:real}
Let $n\geq4$, and let $K\subseteq\R^n$ be a 1-symmetric
convex body that is not an affine image of
$[-1,1]^n$. Then
\[
\ill(K)\leq3\cdot2^{n-2}+1.
\]
\end{theorem}

This improves the bound $2^n-2$ of
Sun and Vritsiou~\cite[Theorem 5.5]{SunVrits24_1sym}
for every $n\geq4$. In dimension three, their bound is $6$,
whereas our construction gives $7$. As in their work, the proof
modifies an illuminating set for the cube so that some directions
can be discarded.

Subsequent work using AI has improved the asymptotic bound to
$2^{n-1}(1+o(1))$ as $n\to\infty$; this result will be presented
in a forthcoming paper \cite{hexagon:2611.00011v1}.

In Section~\ref{sec:complex}, we prove the following strict bound
for complex 1-symmetric bodies.

\begin{theorem}[Classical complex illumination]
\label{thm:ordinary}
Let $n\geq2$, and let $K\subseteq\C^n$ be a 1-symmetric
convex body that is not an affine image of
$\D^n$. Then
\[
\ill(K)\leq2^{n+1}-2<\ill(\D^n).
\]
\end{theorem}

Together with the value of $\ill(\D^n)$ and affine invariance,
this settles Conjecture~\ref{complexHad} within the 1-symmetric
class. The proof modifies an illuminating set for the polydisc,
but the combinatorial construction differs from that used in
the real setting. A related construction gives an illuminating
set that is independent of the body.

\begin{theorem}
\label{thm:universal}
For every $n\geq2$, there is a family of $2^{n+1}-1$
directions in $\C^n$ that illuminates every complex
1-symmetric convex body.
\end{theorem}

Finally, Section~\ref{sec:fractional} transfers the real
combinatorial constructions to the fractional complex setting
by averaging common complex rotations of the corresponding
directions. Applying this procedure to our construction and to
that of~\cite{SunVrits24_1sym} yields the following theorem.

\begin{theorem}[Fractional complex illumination]
\label{thm:fractional}
Let $n\geq2$, and let $K\subseteq\C^n$ be a 1-symmetric
convex body that is not an affine image of $\D^n$.
If $n\geq4$, then
\[
\ill^*(K)\leq 3\cdot2^{n-2}+1 < 2^n. 
\]
For $n=3$ we have $\ill^*(K) \le 6$, and for $n=2$ we have  $\ill^*(K)\leq4$. 
\end{theorem}

The averaging argument is related to the method used for the
fractional illumination of complex zonotopes
in~\cite{Rotem2026}.

\paragraph{Use of AI.}
The mathematical results of this paper were obtained by the authors.
An AI model was used to in simplifying the arguments and
preparing the manuscript.

\section{Definitions and auxiliary results}
\label{sec:preliminaries}

\subsection{Definitions and notation}\label{sec:definitions}

To treat the real and complex settings in parallel, write
\[
\Sphere_{\R}=\{-1,1\},\qquad
\Sphere_{\C}=\{z\in\C:|z|=1\}.
\]
For $I\subseteq[n]$, let $\proj_I$ denote the coordinate
projection onto the coordinates indexed by $I$, listed
in increasing order.

For a nonzero vector $x\in\R^n$ or $x\in\C^n$, define
\[
M_x=\{j\in[n]:|x_j|=\|x\|_\infty\},
\qquad
\supp(x)=\{j\in[n]:x_j\neq0\}.
\]

For $z,w\in\Sphere_{\C}$, define their angular distance by
\[
\ang(z,w)=\arccos\bigl(\operatorname{Re}(\overline{z}w)\bigr).
\]
Let $0<\varphi<\pi/2$ and let
$a\in(\Sphere_{\C}\cup\{0\})^n$ be nonzero. We say that
$c\in\Sphere_{\C}^n$ \emph{illuminates $a$ with margin $\varphi$} if
\[
\ang(c_j,-a_j)<\varphi
\qquad(j\in\supp(a)).
\]
Following \cite{SunVrits24_1sym}, we say that a pair
$(b,k)\in\Sphere_{\R}^n\times[n]$ \emph{deeply illuminates} a nonzero
vector $a\in(\Sphere_{\R}\cup\{0\})^n$ if
\[
b_j=-a_j\quad(j\in\supp(a)),
\qquad k\in\supp(a).
\]
The index $k$ specifies the coordinate that will receive
the entry of large modulus in the illuminating direction.

Similarly, we say that a pair
$(c,k)\in\Sphere_{\C}^n\times[n]$ \emph{deeply illuminates} a nonzero
vector $a\in(\Sphere_{\C}\cup\{0\})^n$ if
\[
\ang(c_j,-a_j)<\pi/2\quad(j\in\supp(a)),
\qquad k\in\supp(a).
\]
The pair \emph{deeply illuminates $a$ with margin $\varphi$} if
$c$ illuminates $a$ with margin $\varphi$ and $k\in\supp(a)$.

\subsection{Auxiliary results}
\label{sec:common}

Scaling preserves illuminating directions:
if $d$ illuminates $x$ in a convex body $K$, then $d$
illuminates $ax$ in $aK$ for every $a>0$.

Let $B=[-1,1]^n$ in the real setting and $B=\D^n$ in the
complex setting. For a 1-symmetric body $K$, the largest
$r>0$ such that $re_j\in K$ is independent of $j\in[n]$.
By unconditionality, after scaling we may
therefore assume that
\[
e_j\in\partial K\quad(j\in[n]),
\qquad K\subseteq B.
\]

There is a unique $\rho>0$ such that
$\rho\one\in\partial K$, and unconditionality gives
\[
\rho B\subseteq K.
\]
Under this normalization, $0<\rho\leq1$, with $\rho=1$
if and only if $K=B$. Moreover, unconditionality implies
that every $x\in\partial K$ satisfying $M_x=[n]$ has
\[
|x_j|=\rho
\qquad(j\in[n]).
\]

The following lemma extends \cite[Lemma 2.1]{SunVrits24_1sym}
to the complex setting.

\begin{lemma}\label{lem:domination}
Let $K\subseteq\C^n$ be a 1-unconditional convex body,
and let $x\in K$ and $y\in\C^n$. If
\[
|y_j|\leq|x_j|
\qquad(j\in[n]),
\]
then $y\in K$.

If, in addition, for every $j\in[n]$ either
$|y_j|<|x_j|$ or $y_j=x_j=0$, then $y\in\intr K$.
\end{lemma}

\begin{proof}
The first assertion follows from unconditionality.
For the second, if $x=0$, then $y=0\in\intr K$.
Otherwise, choose $a\in(0,1)$ such that
\[
|y_j|\leq a|x_j|
\qquad(j\in[n]).
\]
The first assertion gives $y/a\in K$, and hence
$y\in aK\subseteq\intr K$.
\end{proof}

\begin{fact}\label{fact:interpolation}
Let $c\in\Sphere_\C$ and $u\in \C$, and let $0<\tau<1$.
If $|c+u|\leq1-\tau$, then
\[
|c+hu|\leq1-h\tau
\qquad(0\leq h\leq1).
\]
If the initial inequality is strict, the conclusion is
strict for $h>0$.
\end{fact}

\begin{proof}
Apply the triangle inequality to
\[
c+hu=(1-h)c+h(c+u).
\]
\end{proof}

\begin{lemma}\label{lem:contraction}
For every $\varphi\in(0,\pi/2)$, there are
$r,\tau\in(0,1)$ such that
\[
|z+rc|<1-\tau
\]
whenever $z,c\in\Sphere_{\C}$ and
$\ang(c,-z)<\varphi$.
One may take
\[
r=\cos\varphi,
\qquad
\tau=\frac{1-\sin\varphi}{2}.
\]
\end{lemma}

\begin{proof}
Writing $\alpha=\ang(c,-z)$ gives
\[
|z+rc|^2=1+r^2-2r\cos\alpha<\sin^2\varphi.
\]
Since $\sin\varphi<1-\tau$, the conclusion follows.
\end{proof}

The following variant of \cite[Lemma 4.2]{SunVrits24_1sym}
is a key ingredient in our illumination arguments.

\begin{lemma}\label{lem:deep_real}
Let $n\geq2$ and set $\Delta\in (0,1/n)$.
Let $K\subseteq\R^n$ be a 1-symmetric convex body and
$x\in\partial K$. Define
$a\in(\Sphere_{\R}\cup\{0\})^n$ by
\[
a_j=
\begin{cases}
x_j/|x_j|,&j\in M_x,\\
0,&j\notin M_x.
\end{cases}
\]
If $(b,k)\in\Sphere_{\R}^n\times[n]$ deeply illuminates $a$,
then every vector
\[
d=b_ke_k+\sum_{j\neq k}\delta_jb_je_j,
\qquad 0<\delta_j\leq\Delta,
\]
illuminates $x$.
\end{lemma}

In the complex setting, we must also account for the
angular margin $\varphi$. The following proof adapts
that of \cite[Lemma 4.2]{SunVrits24_1sym}.

\begin{lemma}\label{lem:deep}
Let $n\geq2$ and $0<\varphi<\pi/2$.
There is $\Delta\in(0,1)$, depending only on $n$
and $\varphi$, with the following property.

Let $K\subseteq\C^n$ be a 1-symmetric convex body and
$x\in\partial K$. Define
$a\in(\Sphere_{\C}\cup\{0\})^n$ by
\[
a_j=
\begin{cases}
x_j/|x_j|,&j\in M_x,\\
0,&j\notin M_x.
\end{cases}
\]
If $(c,k)\in\Sphere_{\C}^n\times[n]$
deeply illuminates $a$ with margin $\varphi$, then
every vector
\[
d=c_ke_k+\sum_{j\neq k}\delta_jc_je_j,
\qquad 0<\delta_j\leq\Delta,
\]
illuminates $x$.
\end{lemma}

\begin{proof}
Take $r,\tau$ from Lemma~\ref{lem:contraction}, and set
\[
\Delta=\min\left\{\frac12,\frac{\tau}{2rn}\right\}.
\]
Scale $x$ and $K$ together so that $\|x\|_\infty=1$.
By unconditionality,
\[
p:=\sum_{j\in[n]}|x_j|e_j\in K.
\]
If $M_x=[n]$, then $\D^n\subseteq K$ by unconditionality.
Since $\ang(-x_j,d_j/|d_j|)<\pi/2$ for every $j\in [n]$, we have
$x+td\in\intr\D^n\subseteq\intr K$ for all sufficiently
small $t>0$.

Suppose now that $J=[n]\setminus M_x$ is nonempty.
For $j\in J$, define
\[
\alpha_j=1-|x_j|,\qquad
\lambda_0=
\left(1+\sum_{j\in J}\alpha_j^{-1}\right)^{-1},
\qquad
\lambda_j=\frac{\lambda_0}{\alpha_j}.
\]
These numbers are positive and satisfy
$\lambda_0+\sum_{j\in J}\lambda_j=1$.

For $j\in J$, let $p^{(j)}$ be obtained from $p$ by
exchanging coordinates $k$ and $j$.
Since $k\in M_x$, we have $p_k=1$.
Permutation invariance and convexity give
\[
w:=\lambda_0p+\sum_{j\in J}\lambda_jp^{(j)}\in K.
\]
The coordinates of $w$ satisfy
\[
w_j=1\quad(j\in M_x\setminus\{k\}),
\qquad
w_j=p_j+\lambda_0\quad(j\in J),
\qquad
w_k=1-|J|\lambda_0.
\]
Since $0<\alpha_j\leq1$, we have
\[
0<s:=|J|\lambda_0\leq\frac{|J|}{1+|J|}<1.
\]
Define
\[
u:=(1-\tau)p+\tau w\in K,
\qquad
y:=x+srd.
\]

Lemma~\ref{lem:contraction} gives
$|x_k+rc_k|<1-\tau$.
Applying Fact~\ref{fact:interpolation} with $h=s$ yields
\[
|y_k|<1-s\tau=u_k.
\]
For $j\in M_x\setminus\{k\}$, apply the same lemma and fact
with $h=s\delta_j\in(0,1)$ to obtain
\[
|y_j|<1-s\delta_j\tau<1=u_j.
\]
For $j\in J$,
\[
|y_j|
\leq p_j+sr\delta_j
\leq p_j+\frac{s\tau}{2n}
<p_j+\frac{s\tau}{|J|}
=p_j+\tau\lambda_0=u_j.
\]
Thus $|y_i|<u_i$ for every $i\in[n]$.
Lemma~\ref{lem:domination} gives $y\in\intr K$, so $d$
illuminates $x$.
\end{proof}

The following lemma will be used to illuminate the boundary
points $x\in\partial K$ satisfying $M_x=[n]$.

\begin{lemma}\label{lem:equal}
Let $n\geq2$, let $0<\varphi<\pi/2$, and let
$\Delta$ be as in Lemma~\ref{lem:deep}.
Suppose that $K\subseteq\C^n$ is a 1-symmetric convex body
that is not an affine image of the polydisc.
There is $\delta\in(0,\Delta]$ with the following property.

Let $x\in\partial K$ satisfy $M_x=[n]$, and define
\[
a=(x_1/|x_1|,\ldots,x_{n-1}/|x_{n-1}|,0)
\in(\Sphere_{\C}\cup\{0\})^n.
\]
If $(c,k)\in\Sphere_{\C}^n\times[n]$
deeply illuminates $a$ with margin $\varphi$, then
\[
d=c_ke_k+
\Delta\sum_{\substack{j \neq k,n}}c_je_j+
\delta c_ne_n
\]
illuminates $x$.
\end{lemma}

\begin{proof}
Scale $x$ and $K$ together so that
$e_n\in K\subseteq\D^n$.
Then $|x_j|=\rho$ for all $j\in[n]$, where $0<\rho<1$.
Take $r,\tau$ from Lemma~\ref{lem:contraction}, set
$\eta=\Delta\tau/2\in(0,1)$, and define
\[
u=(1-\eta)\rho\one+\eta e_n\in K.
\]
The coordinates of $u$ are
\[
u_j=\rho(1-\eta)\quad(j\in[n-1]),
\qquad
u_n=\rho+\eta(1-\rho).
\]
Choose
\[
\delta=
\min\left\{
\frac{\Delta}{2},
\frac{\eta(1-\rho)}{2\rho r}
\right\}\in(0,\Delta].
\]

The deep illumination assumption gives $k\in[n-1]$.
For every $j\ne n$, Lemma~\ref{lem:contraction} gives
\[
|x_j+\rho r c_j|<\rho(1-\tau).
\]
For $j\ne k,n$, apply
Fact~\ref{fact:interpolation} to $x_j/\rho$ and $rc_j$,
with $h=\Delta$, to obtain
\[
|x_j+\rho r d_j|
<\rho(1-\Delta\tau)<u_j.
\]
At $j=k$, we have
\[
|x_k+\rho r d_k|<\rho(1-\tau)<u_k.
\]
Finally,
\[
|x_n+\rho r d_n|
\leq\rho+\rho r\delta
\leq\rho+\frac{\eta(1-\rho)}{2}
<\rho+\eta(1-\rho)=u_n.
\]
Lemma~\ref{lem:domination} therefore gives
$x+\rho r d\in\intr K$, so $d$ illuminates $x$.
\end{proof}

In the real setting, we have the following simpler analogue.

\begin{lemma}\label{lem:equal_real}
Let $n\geq2$ and set $\Delta\in (0,1/n)$.
Suppose that $K\subseteq\R^n$ is a 1-symmetric convex body
that is not an affine image of the cube.
There is $\delta\in(0,\Delta]$ with the following property.

Let $x\in\partial K$ satisfy $M_x=[n]$, and define
\[
a=(x_1/|x_1|,\ldots,x_{n-1}/|x_{n-1}|,0)
\in(\Sphere_{\R}\cup\{0\})^n.
\]
If $(b,k)\in\Sphere_{\R}^n\times[n]$
deeply illuminates $a$, then
\[
d=b_ke_k+
\Delta\sum_{\substack{j\neq k,n}}b_je_j+
\delta b_ne_n
\]
illuminates $x$.
\end{lemma}

\begin{proof}
Follow the proof of Lemma~\ref{lem:equal}, replacing
$\D^n$ by $[-1,1]^n$ and taking $r=1$ and any
$\tau\in(0,1)$. Indeed, after normalization,
$x_j/\rho=-b_j$ for every $j\in[n-1]$, so
\[
|x_j+\rho b_j|=0<\rho(1-\tau).
\]
The remaining estimates apply without change.
\end{proof}

Lemmata~\ref{lem:deep} and \ref{lem:equal} give the following
proposition, which reduces the illumination problem for
complex 1-symmetric bodies to a combinatorial construction
problem.

\begin{proposition}\label{prop:common}
Let $n\geq2$, and let
$\mathcal C\subseteq\Sphere_{\C}^n\times[n]$
be finite. Suppose that, for some
$\varphi\in(0,\pi/2)$, every nonzero
$a\in(\Sphere_{\C}\cup\{0\})^n$
with $\supp(a)\neq[n]$ is deeply illuminated
with margin $\varphi$ by a member of $\mathcal C$.

If $K\subseteq\C^n$ is a 1-symmetric convex body
that is not an affine image of the polydisc, then
\[
\ill(K)\leq|\mathcal C|.
\]
\end{proposition}

\begin{proof}
Choose $\Delta$ and $\delta$ from
Lemmata~\ref{lem:deep} and \ref{lem:equal}.
For each $(c,k)\in\mathcal C$, define
\[
d_{c,k}=
\begin{cases}
c_ke_k+
\Delta\displaystyle\sum_{\substack{j\neq k,n}}c_je_j+
\delta c_ne_n,&k\ne n,\\[2mm]
c_ne_n+\Delta\displaystyle\sum_{j\ne n}c_je_j,&k=n.
\end{cases}
\]
These are nonzero vectors in $\C^n$.

Let $x\in\partial K$.
If $M_x\neq[n]$, define
$a\in(\Sphere_{\C}\cup\{0\})^n$ by
\[
a_j=
\begin{cases}
x_j/|x_j|,&j\in M_x,\\
0,&j\notin M_x.
\end{cases}
\]
Since $a$ is nonzero and has proper support, some
$(c,k)\in\mathcal C$ deeply illuminates $a$ with margin
$\varphi$. As $0<\delta\leq\Delta$, Lemma~\ref{lem:deep}
implies that $d_{c,k}$ illuminates $x$.

If $M_x=[n]$, set
\[
a=(x_1/|x_1|,\ldots,x_{n-1}/|x_{n-1}|,0).
\]
Again, $a$ is nonzero and has proper support, so some
$(c,k)\in\mathcal C$ deeply illuminates $a$ with margin
$\varphi$. Necessarily $k\ne n$, and
Lemma~\ref{lem:equal} implies that $d_{c,k}$ illuminates $x$.

Thus $\{d_{c,k}:(c,k)\in\mathcal C\}$ illuminates $K$,
and $\ill(K)\leq|\mathcal C|$.
\end{proof} 
The real counterpart follows in the same way.

\begin{proposition}\label{prop:common_real}
Let $n\geq2$, and let
$\mathcal B\subseteq\Sphere_{\R}^n\times[n]$
be finite. Suppose that every nonzero
$a\in(\Sphere_{\R}\cup\{0\})^n$
with $\supp(a)\neq[n]$ is deeply illuminated by a member
of $\mathcal B$.

If $K\subseteq\R^n$ is a 1-symmetric convex body
that is not an affine image of the cube, then
\[
\ill(K)\leq|\mathcal B|.
\]
\end{proposition}

\begin{proof}
Follow the proof of Proposition~\ref{prop:common}, using
Lemmata~\ref{lem:deep_real} and \ref{lem:equal_real}
in place of their complex counterparts.
\end{proof}

\section{Improved illumination bounds for real
1-symmetric bodies}\label{sec:real}

For every $n\geq2$, we construct a family of pairs
$(b,k)\in\Sphere_\R^n\times[n]$ satisfying the hypothesis
of Proposition~\ref{prop:common_real}. For $n\geq4$, this
improves the bound $2^n-2$ of \cite{SunVrits24_1sym}
for the illumination numbers of real 1-symmetric convex
bodies that are not affine images of the cube.
The same family will be used in Section~\ref{sec:fractional}.

\begin{proposition}\label{lem:signs}
For every $n\geq2$, there is a family
$\mathcal B\subseteq\Sphere_\R^n\times[n]$ of cardinality
\[
|\mathcal B|=3\cdot2^{n-2}+1
\]
such that every nonzero
$a\in(\Sphere_{\R}\cup\{0\})^n$
with $\supp(a)\neq[n]$ is deeply illuminated by a member
of $\mathcal B$.
\end{proposition}
\begin{proof}
For $n\geq3$, \cite[Proposition 4.6]{SunVrits24_1sym}
provides a family
\[
\mathcal B_0\subseteq\Sphere_\R^{n-1}\times[n-1]
\]
of cardinality $2^{n-1}$ such that every nonzero
$a\in(\Sphere_\R\cup\{0\})^{n-1}$, including vectors
with full support, is deeply illuminated by a member
of $\mathcal B_0$. For $n=2$, the family
$\mathcal B_0=\{(1,1),(-1,1)\}$ has the same property.

Append the coordinate $-1$ to the vector component of
each pair in $\mathcal B_0$, retaining its assigned index.
This gives
\[
\mathcal B_1=
\{((b,-1),k):(b,k)\in\mathcal B_0\}
\subseteq\Sphere_\R^n\times[n],
\]
of cardinality $2^{n-1}$.

Next, let
\[
\mathcal B_2=
\left\{
(b,n):
b\in\Sphere_\R^n,\ b_n=1,\
\#\{j\in[n]:b_j=1\}\text{ is even}
\right\}.
\]
There are $2^{n-2}$ such pairs.

Finally, choose any $b^*\in\Sphere_\R^n$ with $b^*_n=-1$,
and set
\[
\mathcal B=
\mathcal B_1\cup\mathcal B_2\cup\{(b^*,n)\}.
\]
The three families are pairwise disjoint: pairs in
$\mathcal B_1$ have assigned index in $[n-1]$, whereas
those in the other two families have assigned index $n$
and opposite signs in their last coordinate. Hence
\[
|\mathcal B|=2^{n-1}+2^{n-2}+1=3\cdot2^{n-2}+1.
\]

Let $a\in(\Sphere_\R\cup\{0\})^n$ be nonzero with proper
support. We show that a member of $\mathcal B$ deeply
illuminates $a$.

If $a_n=0$, then $\proj_{[n-1]}(a)$ is nonzero.
Choose a member of $\mathcal B_0$ that deeply illuminates
this projection. The corresponding member of
$\mathcal B_1$ deeply illuminates $a$.
The same argument applies when $a_n=1$ and
$\supp(a)\neq\{n\}$. If $a=e_n$, use $(b^*,n)$.

It remains to consider $a_n=-1$. Since $a$ has proper
support, at least one coordinate indexed by $[n-1]$ is zero.
Prescribe
\[
b_j=-a_j\qquad(j\in\supp(a)),
\]
and choose the signs at the zero coordinates so that
the total number of positive coordinates of $b$ is even.
Then $b_n=1$, so $(b,n)\in\mathcal B_2$, and this pair
deeply illuminates $a$.
\end{proof}

Propositions~\ref{prop:common_real} and \ref{lem:signs}
together imply Theorem~\ref{thm:real}.

\begin{remark}
The same argument applies in dimensions two and three.
For $n=2$, it gives the bound $4=2^n$.
For $n=3$, it gives the bound $7$, which is weaker than
the bound $6$ established in \cite{SunVrits24_1sym}.
Thus, the bound improves on $2^n-2$ for $n\geq4$.
\end{remark}

\section{Classical illumination of complex
1-symmetric bodies}\label{sec:complex}

In this section, we prove Theorem~\ref{thm:ordinary},
settling the classical illumination conjecture for complex
1-symmetric bodies in dimensions $n\geq2$.

We first show that a finite family providing deep
illumination admits a uniform angular margin $\varphi$.

\begin{lemma}\label{lem:margin}
Let $n\geq2$, and let
$\mathcal C\subseteq\Sphere_\C^n\times[n]$
be finite. Suppose that every nonzero
$a\in(\Sphere_\C\cup\{0\})^n$ with
$\supp(a)\neq[n]$ is deeply illuminated by a member
of $\mathcal C$.
Then there is $\varphi\in(0,\pi/2)$ such that
every such vector $a$ is deeply illuminated with
margin $\varphi$ by a member of $\mathcal C$.
\end{lemma}

\begin{proof}
For every nonempty proper subset $J\subsetneq[n]$, define
\[
g_J(a)=
\max_{\substack{(c,k)\in\mathcal C\\k\in J}}
\min_{j\in J}
\{-\operatorname{Re}(\overline{a_j}c_j)\},
\qquad a\in(\Sphere_\C)^J.
\]
Applying the assumption to the extension of $a$ by zero
outside $J$ shows that the maximum is over a nonempty
set and that $g_J(a)>0$.
Since $g_J$ is continuous and $(\Sphere_\C)^J$ is compact,
\[
m_J:=\min_{a\in(\Sphere_\C)^J}g_J(a)>0.
\]
There are only finitely many nonempty proper subsets
$J\subsetneq[n]$, so
\[
m:=\min_{\varnothing\neq J\subsetneq[n]}m_J>0.
\]
Choose $\varphi\in(0,\pi/2)$ such that $\cos\varphi<m$.
For every such $J$ and every $a\in(\Sphere_\C)^J$, a pair
$(c,k)$ attaining the maximum in the definition of $g_J(a)$
satisfies $k\in J$ and
\[
-\operatorname{Re}(\overline{a_j}c_j)\geq m>\cos\varphi
\qquad(j\in J).
\]
Thus $\ang(c_j,-a_j)<\varphi$ for every $j\in J$,
which proves the claim.
\end{proof}

\begin{remark}

For the family constructed in Proposition~\ref{prop:circle},
one may take
\[
\varphi=\frac{\pi}{2}-\frac{\pi}{4(2^{n+1}-1)}.
\]
Indeed, set $q=2^{n+1}-1$ and
$L=\frac12-\frac{1}{2q}$. With $m=2$, the estimate
establishing property~(P2) in
\cite[proof of Proposition 2.7]{Rotem2026}
bounds the oriented coordinate distances by
$1-2^n/q=L$. Thus, writing
\[
P=\{(u,2u,\ldots,2^{n-1}u):u\in U_0\}\subseteq\T^n,
\]
we obtain
\[
\T^n=\bigcup_{p\in P}(p+[0,L]^n).
\]
Translating this covering by
$-(L/2)\one$ gives
\[
\T^n=\bigcup_{p\in P}
\bigl(p+[-L/2,L/2]^n\bigr).
\]
Passing to $\Sphere_\C^n$ and using the coordinate
permutations from Lemma~\ref{same_set}, we conclude
that for every $J\subseteq[n+1]$ with $|J|=n$
and every $y\in\Sphere_\C^n$, there is $w\in F_J$
such that
\[
\ang(-y_j,w_j)\leq\pi L
=\frac{\pi}{2}-\frac{\pi}{2q}<\varphi
\qquad(j\in[n]).
\]
\end{remark}

It therefore suffices to construct a finite family
$\mathcal C\subseteq\Sphere_\C^n\times[n]$ that deeply
illuminates every nonzero
$a\in(\Sphere_\C\cup\{0\})^n$ with $\supp(a)\neq[n]$
and satisfies
\[
|\mathcal C|\leq\ill(\D^n)-1=2^{n+1}-2.
\]
Indeed, Lemma~\ref{lem:margin} provides a uniform margin
$\varphi$, and Proposition~\ref{prop:common} then gives
$\ill(K)\leq|\mathcal C|$ for every complex 1-symmetric
convex body $K$ that is not an affine image of the polydisc.

We use the construction from \cite[Section 2]{Rotem2026}.
Set
\[
q=2^{n+1}-1,
\qquad
U_0=\{j/q:j=0,\ldots,q-1\}.
\]
For $u\in U_0$, define $v(u)\in\Sphere_\C^{n+1}$ by
\[
v(u)_j=\exp(2\pi\ii\,2^{j-1}u),
\qquad j\in[n+1],
\]
and set $V=\{v(u):u\in U_0\}$.

\begin{lemma}\label{same_set}
Let $J\subseteq[n+1]$ have cardinality $n$, and set
\[
F_J:=\proj_J(V).
\]
Then for every $y\in\Sphere_\C^n$, there exists $w\in F_J$
such that
\[
\ang(-y_j,w_j)<\pi/2
\qquad(j\in[n]).
\]
\end{lemma}

\begin{proof}
The construction in \cite[proof of Proposition 2.7]{Rotem2026}
shows that $F_{[n]}$ has the required property.
We show that $F_J$ agrees with $F_{[n]}$ up to a coordinate
permutation.

If $J=[n]$, there is nothing to prove. Otherwise, let
$\{N\}=[n+1]\setminus J$, so $N\in[n]$.
Since $q$ is odd, multiplication by $2^N$ modulo $1$
is a bijection on $U_0$. Hence
\[
F_{[n]}=
\left\{
\left(\exp(2\pi\ii\,2^{j+N-1}u)\right)_{j\in[n]}
:u\in U_0
\right\}.
\]
As $2^{n+1}\equiv1\pmod q$ and $qu\in\mathbb Z$,
we may reduce the exponents of $2$ modulo $n+1$.
The resulting exponents are
\[
N,\ldots,n,0,\ldots,N-2,
\]
where the second range is empty if $N=1$.
These are precisely the elements of
$\{0,\ldots,n\}\setminus\{N-1\}$, which index the powers
of $2$ occurring in $F_J$.
Thus a fixed coordinate permutation maps $F_{[n]}$
onto $F_J$, and the conclusion follows.
\end{proof}

The preceding lemma is the key to constructing the desired family.

\begin{proposition}\label{prop:circle}
For every $n\geq2$, there is a family
$\mathcal C\subseteq\Sphere_\C^n\times[n]$
of cardinality $2^{n+1}-2$ that deeply illuminates
every nonzero
$a\in(\Sphere_\C\cup\{0\})^n$ with proper support.
\end{proposition}

\begin{proof}

Let
\[
S_1=\{v\in V:\operatorname{Im}v_1>0\}.
\]
For $k\in[n]\setminus\{1\}$, put
\[
V_k=
\{v\in V:\operatorname{Im}v_j<0
\text{ for every }j\in[k-1]\}.
\]
For $2\leq k<n$, set $S_k=V_k\setminus V_{k+1}$,
and set $S_n=V_n$.

If $u\in U_0$ is nonzero, no coordinate of $v(u)$ is real.
Indeed, since $q$ is odd, multiplication by a power of two
modulo $1$ permutes $U_0\setminus\{0\}$, and $1/2\notin U_0$.
Consequently, $S_1,\ldots,S_n$ partition
$V\setminus\{\one\}$, where $\one\in\C^{n+1}$.

For $k\in[n-1]$, a vector $v\in V$ belongs to $S_k$
precisely when its first $k-1$ coordinates have negative
imaginary part and its $k$-th coordinate has positive
imaginary part. A vector $v\in V$ belongs to $S_n$
precisely when its first $n-1$ coordinates have negative
imaginary part.

By Lemma~\ref{same_set}, for every $J\subseteq[n+1]$
with $|J|=n$ and every $y\in\Sphere_\C^n$, there exists
$w\in\proj_J(V)$ such that
\[
\ang(-y_j,w_j)<\pi/2
\qquad(j\in[n]).
\]
If $y$ has a coordinate in $\{\pm\ii\}$, then
$\one\in\Sphere_\C^n$ cannot satisfy these inequalities.
Thus $w\in\proj_J(V\setminus\{\one\})$, where the removed
vector $\one$ lies in $\C^{n+1}$.

Define
\[
\mathcal C=
\bigcup_{k=1}^n
\left\{
(\proj_{\{2,\ldots,n+1\}}v,k):v\in S_k
\right\}.
\]
The projection $\proj_{\{2,\ldots,n+1\}}$ is injective
on $V$: its first coordinate is $\exp(4\pi\ii u)$,
which determines $u\in U_0$ uniquely because $q$ is odd.
Since $S_1,\ldots,S_n$ partition $V\setminus\{\one\}$,
\[
|\mathcal C|=q-1=2^{n+1}-2.
\]

Fix a nonzero vector
$a\in(\Sphere_\C\cup\{0\})^n$ with proper support,
and let $k_0=\min\supp(a)$.

We construct $y\in\Sphere_\C^n$ by filling the zero
coordinates of $a$ with values from $\{\pm\ii,1\}$ and,
when necessary, shifting some of its nonzero coordinates.
We then choose a projection onto $n$ coordinates and find
$v\in V\setminus\{\one\}$ whose projection $w$ illuminates $y$.
The first coordinates of $y$ determine which $S_k$ contains
$v$, ensuring that
\[
c=\proj_{\{2,\ldots,n+1\}}(v)
\]
illuminates $a$ and that $k\in\supp(a)$.

Suppose first that $a_m=0$ for some $m>k_0$.
Define $y\in\Sphere_\C^n$ by
\[
y_j=
\begin{cases}
\ii,&j<k_0,\\
-\ii,&j=k_0,\\
a_{j-1},&k_0<j\leq m,\ a_{j-1}\neq0,\\
1,&k_0<j\leq m,\ a_{j-1}=0,\\
a_j,&m<j\leq n,\ a_j\neq0,\\
1,&m<j\leq n,\ a_j=0.
\end{cases}
\]
Since $y_{k_0}=-\ii$, Lemma~\ref{same_set} and the preceding
observation give $v\in V\setminus\{\one\}$ such that
\[
w:=\proj_{[n+1]\setminus\{m+1\}}(v)
\]
satisfies
\[
\ang(-y_j,w_j)<\pi/2
\qquad(j\in[n]).
\]
As $m>k_0$, this implies
\[
\operatorname{Im}v_j<0\quad(j<k_0),
\qquad
\operatorname{Im}v_{k_0}>0.
\]
Thus $v\in S_{k_0}$. Set
\[
c=\proj_{\{2,\ldots,n+1\}}(v).
\]
For $j\in\supp(a)$ with $k_0\leq j<m$, we have
\[
w_{j+1}=v_{j+1}=c_j,
\qquad y_{j+1}=a_j.
\]
For $j\in\supp(a)$ with $j>m$, we have
\[
w_j=v_{j+1}=c_j,
\qquad y_j=a_j.
\]
Since $a_j=0$ for $j<k_0$ and for $j=m$, these identities
give
\[
\ang(-a_j,c_j)<\pi/2
\qquad(j\in\supp(a)).
\]
Together with $k_0\in\supp(a)$, this shows that
$(c,k_0)\in\mathcal C$ deeply illuminates $a$.

Suppose now that $a_j\neq0$ for every $j\geq k_0$.
Proper support implies $k_0>1$. Define
\[
y_j=
\begin{cases}
\ii,&j<k_0,\\
a_j,&j\geq k_0.
\end{cases}
\]
Since $y_1=\ii$, choose $v\in V\setminus\{\one\}$ such that
\[
w:=\proj_{[n+1]\setminus\{k_0\}}(v)
\]
satisfies
\[
\ang(-y_j,w_j)<\pi/2
\qquad(j\in[n]).
\]
Set
\[
c=\proj_{\{2,\ldots,n+1\}}(v).
\]
For every $j\in\supp(a)=\{k_0,\ldots,n\}$, we have
\[
w_j=v_{j+1}=c_j,
\qquad y_j=a_j,
\]
so $\ang(-a_j,c_j)<\pi/2$.
Moreover, $y_j=\ii$ for $j<k_0$ implies
$\operatorname{Im}v_j<0$ for these indices. Hence
\[
v\in V_{k_0}=S_{k_0}\cup\cdots\cup S_n.
\]
Thus $v\in S_k$ for some $k\geq k_0$, and consequently
$(c,k)\in\mathcal C$ with $k\in\supp(a)$.
This pair deeply illuminates $a$.
\end{proof}

Theorem~\ref{thm:ordinary} follows from
Proposition~\ref{prop:circle}, Lemma~\ref{lem:margin},
and Proposition~\ref{prop:common}.

The only dependence on the body $K$ in the construction
is through the choice of $\delta$ in Lemma~\ref{lem:equal}.
If the family deeply illuminates vectors with full support
as well, Lemma~\ref{lem:deep} applies to every boundary
point, yielding the following universal version of
Proposition~\ref{prop:common}.

\begin{proposition}\label{prop:all}
Let $n\geq2$, and let
$\mathcal C\subseteq\Sphere_{\C}^n\times[n]$
be finite. Suppose that every nonzero
$a\in(\Sphere_{\C}\cup\{0\})^n$ is deeply illuminated
by a member of $\mathcal C$.

Then there is a set of $|\mathcal C|$ vectors in $\C^n$
that simultaneously illuminates every complex
1-symmetric convex body in $\C^n$.
\end{proposition}

\begin{proof}
The proof of Lemma~\ref{lem:margin}, now applied to all
nonempty subsets $J\subseteq[n]$, gives a uniform margin
$\varphi\in(0,\pi/2)$.
Choose $\Delta\in(0,1)$ from Lemma~\ref{lem:deep}, and set
\[
D=
\left\{
c_ke_k+\Delta\sum_{\substack{j\neq k}}c_je_j
:(c,k)\in\mathcal C
\right\}.
\]
Since $\Delta<1$, the unique coordinate of modulus one
determines $k$, and the remaining coordinates then
determine $c$. Thus $|D|=|\mathcal C|$.

Let $K\subseteq\C^n$ be any 1-symmetric convex body and
$x\in\partial K$. Define
\[
a_j=
\begin{cases}
x_j/|x_j|,&j\in M_x,\\
0,&j\notin M_x.
\end{cases}
\]
Some $(c,k)\in\mathcal C$ deeply illuminates $a$ with
margin $\varphi$. Lemma~\ref{lem:deep} implies that the
corresponding vector in $D$ illuminates $x$.
Since $D$ does not depend on $K$, the conclusion follows.
\end{proof}

Adding one pair to the preceding construction gives a
universal illuminating set of cardinality
$2^{n+1}-1=\ill(\D^n)$.

\begin{proof}[Proof of Theorem~\ref{thm:universal}]
Let $\mathcal C$ be the family constructed in the proof
of Proposition~\ref{prop:circle}, and set
\[
\widetilde{\mathcal C}
=\mathcal C\cup\{(\one,1)\},
\]
where $\one\in\Sphere_\C^n$.
Every nonzero $a\in(\Sphere_\C\cup\{0\})^n$ with proper
support is deeply illuminated by a member of $\mathcal C$.

The vector components of the pairs in
$\widetilde{\mathcal C}$ form
\[
\proj_{\{2,\ldots,n+1\}}(V).
\]
By Lemma~\ref{same_set}, for every $a\in\Sphere_\C^n$
there is $(c,k)\in\widetilde{\mathcal C}$ such that
\[
\ang(-a_j,c_j)<\pi/2
\qquad(j\in[n]).
\]
Since $\supp(a)=[n]$, the condition $k\in\supp(a)$ is
automatic. Thus $\widetilde{\mathcal C}$ deeply illuminates
every nonzero vector in $(\Sphere_\C\cup\{0\})^n$.

The injectivity of $\proj_{\{2,\ldots,n+1\}}$ on $V$
ensures that $(\one,1)\notin\mathcal C$, so
\[
|\widetilde{\mathcal C}|=|\mathcal C|+1=2^{n+1}-1.
\]
Proposition~\ref{prop:all} completes the proof.
\end{proof}

\section{Fractional illumination of complex
1-symmetric bodies}\label{sec:fractional}

We obtain fractional bounds by averaging common rotations
of a finite family of directions from the real setting.
The method is in the same spirit as the averaging argument
used for complex zonotopes in
\cite[Lemma 3.6]{Rotem2026}.

Let $Y$ be a finite family of nonzero vectors in $\C^n$,
and let $U$ be the uniform probability measure on $[0,2\pi)$.
For each $y\in Y$, let $\mu_y$ be the push-forward of $U$
under the map
\[
\theta\longmapsto e^{\ii\theta}y,
\]
and set
\[
\mu_Y:=\sum_{y\in Y}\mu_y.
\]
The measure $\mu_Y$ has total mass $|Y|$, with
multiplicities counted.

\begin{lemma}\label{lem:averaging}
Let $K\subseteq\C^n$ be a convex body.
Suppose that, for every $x\in\partial K$, the
set of angles $\theta$ for which
$e^{\ii\theta}Y$ contains a direction illuminating
$x$ has $U$-measure at least $\lambda>0$.
Then $\lambda^{-1}\mu_Y$ is an illumination
measure and
\[
\ill^*(K)\leq\frac{|Y|}{\lambda}.
\]
\end{lemma}

\begin{proof}
For $x\in\partial K$ and $y\in Y$, let
\[
\Theta_{x,y}=
\{\theta :e^{\ii\theta}y\in I_K(x)\}\subseteq [0,2\pi).
\]
These sets are measurable, hence
\[
\mu_Y(I_K(x))
=\sum_{y\in Y}U(\Theta_{x,y})
\geq U\left(\bigcup_{y\in Y}\Theta_{x,y}\right)
\geq\lambda.
\]
Thus $\lambda^{-1}\mu_Y$ is an illumination measure of total mass $|Y|/\lambda $, which gives the claimed bound. 
\end{proof}
The next proposition uses a combinatorial construction
from the real setting to obtain a fractional illumination
bound in the complex setting.

\begin{proposition}\label{prop:fractional}
Let $n\geq2$, and let
$\mathcal B\subseteq\Sphere_\R^n\times[n]$
be finite. Suppose that every nonzero
$a\in(\Sphere_\R\cup\{0\})^n$ with proper support
is deeply illuminated by a member of $\mathcal B$.

If $K\subseteq\C^n$ is a 1-symmetric convex body
that is not an affine image of the polydisc, then
\[
\ill^*(K)\leq|\mathcal B|.
\]
\end{proposition}

\begin{proof}
Fix $\lambda\in(0,1)$, and choose
$\varphi\in(0,\pi/2)$ so that
\[
1-n\left(1-\frac{2\varphi}{\pi}\right)\geq\lambda.
\]
Choose $\Delta,\delta$ from
Lemmata~\ref{lem:deep} and \ref{lem:equal}.
For each $(b,k)\in\mathcal B$, define
\[
y_{b,k}=
\begin{cases}
b_ke_k+
\Delta\displaystyle\sum_{\substack{j\neq k,n}}b_je_j+
\delta b_ne_n,&k\ne n,\\[2mm]
b_ne_n+\Delta\displaystyle\sum_{j\ne n}b_je_j,&k=n,
\end{cases}
\]
and set $Y:=\{y_{b,k}:(b,k)\in\mathcal B\}$.

Fix $x\in\partial K$. For each $j\in[n]$, write
\[
x_j=|x_j|e^{\ii\beta_j},
\]
where $\beta_j\in[0,2\pi)$ is chosen arbitrarily if $x_j=0$.
Let $E_j$ be the set of angles $\theta\in[0,2\pi)$
for which $e^{\ii\theta}$ is at angular distance less than
$\varphi$ from either $e^{\ii\beta_j}$ or $-e^{\ii\beta_j}$.
These two arcs are disjoint, so
\[
U(E_j)=\frac{2\varphi}{\pi}.
\]
Consequently,
\[
U\left(\bigcap_{j=1}^nE_j\right)
\geq1-\sum_{j=1}^nU(E_j^c)
=1-n\left(1-\frac{2\varphi}{\pi}\right)
\geq\lambda.
\]

Fix $\theta\in\bigcap_{j=1}^nE_j$.
For each $j\in[n]$, choose $s_j\in\{-1,1\}$ such that
\[
\ang(e^{\ii\theta}s_j,-e^{\ii\beta_j})<\varphi.
\]

If $M_x\neq[n]$, define
$a\in(\Sphere_\R\cup\{0\})^n$ by
\[
a_j=
\begin{cases}
-s_j,&j\in M_x,\\
0,&j\notin M_x.
\end{cases}
\]
The assumption gives $(b,k)\in\mathcal B$ with
$b_j=s_j$ for $j\in M_x$ and $k\in M_x$.
Thus $(e^{\ii\theta}b,k)$ deeply illuminates, with margin
$\varphi$, the vector whose coordinates are $x_j/|x_j|$
on $M_x$ and zero elsewhere.
Lemma~\ref{lem:deep} therefore implies that
$e^{\ii\theta}y_{b,k}$ illuminates $x$.

If $M_x=[n]$, set
\[
a=(-s_1,\ldots,-s_{n-1},0).
\]
The assumption gives $(b,k)\in\mathcal B$ with
$b_j=s_j$ for $j\in[n-1]$ and $k\in[n-1]$.
Hence $(e^{\ii\theta}b,k)$ deeply illuminates
\[
(x_1/|x_1|,\ldots,x_{n-1}/|x_{n-1}|,0)
\]
with margin $\varphi$.
Lemma~\ref{lem:equal} implies that
$e^{\ii\theta}y_{b,k}$ illuminates $x$.

Thus, for every $x\in\partial K$, the set of angles
$\theta$ for which $e^{\ii\theta}Y$ contains a direction
illuminating $x$ has $U$-measure at least $\lambda$.
Lemma~\ref{lem:averaging} gives
\[
\ill^*(K)\leq\frac{|Y|}{\lambda}
\leq\frac{|\mathcal B|}{\lambda}.
\]
Letting $\lambda\uparrow1$ proves the claim.
The directions and measures may depend on $\lambda$;
no limiting measure is needed.
\end{proof}

\begin{proof}[Proof of Theorem~\ref{thm:fractional}]
For every $n\geq2$, Proposition~\ref{lem:signs} provides
a family of cardinality $3\cdot2^{n-2}+1$ that deeply
illuminates every nonzero
$a\in(\Sphere_\R\cup\{0\})^n$ with proper support.
For $n\geq3$, \cite[Lemma 5.6]{SunVrits24_1sym} provides
such a family of cardinality $2^n-2$.
Applying Proposition~\ref{prop:fractional} to each family
gives
\[
\ill^*(K)\leq
\min\{3\cdot2^{n-2}+1,2^n-2\}<2^n
\qquad(n\geq3).
\]
Together with $\ill^*(\D^n)=2^n$ and affine invariance,
this settles the fractional complex illumination conjecture
for 1-symmetric bodies in dimensions $n\geq3$.

For $n=2$, the first family gives $\ill^*(K)\leq4$.
\end{proof}

\bibliographystyle{amsplain_Abr_NoDash}
\bibliography{citations_updated}

\end{document}